\documentclass[12pt,reqno]{amsart}
\usepackage{microtype}
\usepackage{amsmath}
\usepackage{amssymb}
\usepackage{amsfonts}
\usepackage{amsthm}
\usepackage[abbrev,shortalphabetic]{amsrefs}

\usepackage{cite}
\usepackage{enumerate}
\usepackage{hyperref}
\usepackage[dvipsnames]{xcolor}
\hypersetup{
    colorlinks,
    linkcolor=Maroon,
    citecolor=OliveGreen,
    urlcolor=MidnightBlue
}

\def\F{\mathbb{F}} % field
\newcommand\opr[1]{\operatorname{#1}}
\def\Cay{\opr{Cay}} %Cayley
\def\supp{\opr{supp}} %support

\def\diam{\opr{diam}} %diameter of a group

\newcommand\floor[1]{\left\lfloor{#1}\right\rfloor} %floor
\newcommand\ceil[1]{\left\lceil{#1}\right\rceil} %ceiling
\usepackage[capitalize,nameinlink]{cleveref}
\crefname{equation}{}{}
\numberwithin{equation}{section}
\newtheorem{theorem}{Theorem}[section]
\newcommand{\newthm}[2]{
    \newtheorem{#1}[theorem]{#2}
    \AddToHook{env/#1/begin}{\crefalias{theorem}{#1}}
}
\newthm{proposition}{Proposition}
\newthm{lemma}{Lemma}
\newthm{corollary}{Corollary}
\newthm{conjecture}{Conjecture}
\theoremstyle{definition}
\newthm{definition}{Definition}
\theoremstyle{remark}
\newthm{remark}{Remark}

\title{Finite groups of uniform sublogarithmic diameter}
\author{Engun Bayasgalan}
\address{Mathematics Institute, Zeeman Building, University of Warwick, Coventry~CV4~7AL, UK}
\email{Engun.Bayasgalan@warwick.ac.uk}
\thanks{EB is supported by the Warwick Mathematics Institute Centre for Doctoral Training and gratefully acknowledges funding from the University of Warwick.}

\begin{document}

\begin{abstract}
    Let $\diam(G)$ denote the maximum diameter of an undirected Cayley graph of a finite group $G$, taken over all generating sets. An elementary volume argument gives 
    \[
    \diam(G) \gg \frac{\log |G|}{\log \log |G|}
    \]
    for all finite groups $G$ of sufficiently large order. In this note, it is shown that this bound is sharp up to a constant factor. For each fixed prime $p$, the free Frattini-class-$2$ $p$-group $H_{p,d}$ on $d$ generators satisfies
    \[
    \diam(H_{p,d}) \asymp_p \frac{\log|H_{p,d}|}{\log\log |H_{p,d}|}
    \]
    as $d \to \infty$. More generally, every finite $p$-group of Frattini class at most $2$ with minimum number of generators $d \ge 2$ has diameter $O_p(d^2/\log d)$. The proof uses decompositions of graphs into complete bipartite subgraphs to obtain short words representing products of commutators.
\end{abstract}

\maketitle
%\tableofcontents

\section{Introduction}
\label{sec:intro}
For a finite group $G$ and a generating set $X$, write $\diam(G,X)$ for the diameter of the undirected Cayley graph $\Cay(G,X)$. The word length $\ell_X(g)$ of an element $g \in G$ is the least integer $r\geq 0$ such that $g$ is a product of $r$ elements of $X \cup X^{-1}$. With this notation,
\[
\diam(G,X)= \max_{g\in G} \ell_X(g).
\]
The \emph{diameter} of $G$, denoted by $\diam(G)$, is the maximum of $\diam(G,X)$ over all generating sets $X$ of $G$. It is well known and easy to see that 
\begin{equation}
\label{eq:gen-bound}
    \diam(G) \ge \frac{\log |G|}{\log(2d+1)},
\end{equation} 
where $d=d(G)$ is the minimal number of generators of $G$. Since $d(G) \le \log_2 |G|$, it follows that $\diam(G) \ge c \log |G|/\log \log |G|$ for some universal constant $c>0$. In fact, one can take $c=1$ if $|G|$ is sufficiently large: see \cref{lem:lowerbound} in \cref{sec:conc}.

In this paper, it is shown that, perhaps surprisingly, this bound is sharp up to the multiplicative constant. That is:
\begin{theorem}
\label{thm:sublogdiam}
    Fix a prime $p$. Let $H_{p,d}$ be the free Frattini-class-2 $p$-group on $d$ generators, where $d \ge \max\{3,\ceil{\log p}\}$. Then
    \[
    \diam(H_{p,d}) \leq C_p\frac{\log|H_{p,d}|}{\log\log|H_{p,d}|},
    \]
    where $C_p>0$ depends only on $p$. In particular, fixing $p$ and letting $d \to \infty$ yields a family of finite groups with uniform sublogarithmic diameter.
\end{theorem}
The parameter $d$ above is the size of any minimal generating set of the groups $H_{p,d}$. Answering a question of Lubotzky \cite{L}, Ab\'{e}rt and Babai \cite{AB} constructed an infinite family of two-generated groups with worst-case diameter $O(\log |G|)$. The volume bound \cref{eq:gen-bound} shows that this is the smallest possible order of magnitude for a family with a bounded number of generators. \cref{thm:sublogdiam} shows that allowing the minimum number of generators to grow makes it possible to attain the universal lower bound $\log |G| /\log \log |G|$ up to a constant factor.

The groups $H_{p,d}$ considered in this paper appear in Higman's seminal work~\cite{H} on enumerating $p$-groups and continue to play an important role in more recent structural and probabilistic investigations, including the work of Eberhard and Sabatini~\cite{ES}. These groups are studied through their associated linear-algebraic data; the basic structural facts are recalled in \cref{sec:sublog}. For a more thorough understanding, the reader can also refer to the paper of Vaughan-Lee~\cite{VL}. By \cite[\S3]{ES}, $H_{p,d}$ is a quotient of the free group on $d$ generators by a fully invariant subgroup. Thus any bijection from the images of the free generators onto a minimal generating set extends to a surjective endomorphism, hence an automorphism. Consequently, all minimal generating sets give isomorphic Cayley graphs and therefore the same diameter.

The proof of \cref{thm:sublogdiam} relies on a connection between word length and a classical problem in graph theory. Let $X=\{x_1, \dots, x_d\}$ be a minimal generating set of $H=H_{p,d}$. Every element $g \in H$ has an expression
\[
g = x_1^{t_1}\dots x_d^{t_d} \prod_{1\le i < j \le d} [x_i,x_j]^{a_{i,j}},
\]
where $-p^2/2 < t_i \le p^2/2$ and $-p/2 < a_{i,j} \le p/2$ are integers. The first product costs $O_p(d)$ letters, and the second can involve all $\binom{d}{2}$ independent commutators, giving the immediate bound $O_p(d^2)$. However, in a group of nilpotency class at most two, commutators are central. Thus, for any disjoint subsets $S,T \subseteq \{1,\dots,d\}$ we have
\[
\left[\prod_{i \in S} x_i, \prod_{j \in T} x_j \right]=\prod_{i \in S, j \in T} [x_i,x_j],
\]
where the products on the left are taken in increasing index order. The product on the right contains one commutator for each of the $|S||T|$ edges of a complete bipartite graph (or \emph{biclique}) with parts $S$ and $T$, while the word on the left has length at most $2(|S|+|T|)$. For example, if $|S|=|T|=m$, the right-hand side consists of $m^2$ commutators. Writing these out separately takes $4m^2$ letters, whereas the word on the left uses $4m$ letters. When $p=2$, a product of commutators corresponds to a simple graph on $d$ vertices. This observation motivates the study of partitions of the edge set of a graph into bicliques of small total vertex \emph{cost}, where the cost of a biclique is the number of its vertices. If $C$ is the total vertex cost of a biclique partition of the corresponding graph, then $\ell_X(g) \le 2d+2C$. The simple graph records only which commutator exponents are nonzero. For $p=2$, this determines them completely. For odd $p$, the exponents for each of the commutators must be recorded. This naturally leads to weighted directed graphs, with the directions and weights of the edges encoding the signs and magnitudes of the exponents of the commutators, respectively.

Chung, Erd\H{o}s, and Spencer~\cite{CES} established the optimal order of the worst-case total vertex cost for biclique coverings of simple graphs. Tuza~\cite{T} also obtained the optimal order of magnitude for covers with the same vertex cost. Subsequently, Erd\H{o}s and Pyber~\cite{EP} established the stronger result about the number of bicliques containing each vertex. 

For completeness, \cref{sec:graph} gives elementary bounds on the total cost of biclique partitions, first for simple graphs and then for weighted directed graphs. The explicit constants obtained in \cref{sec:graph} enter the proof of \cref{thm:sublogdiam} in \cref{sec:sublog}.

\subsection*{Acknowledgements} The author would like to express gratitude to Dr Sean Eberhard for introducing this problem to him, giving helpful insights, and having many fruitful discussions. The author also thanks Ben Fearnhead for a useful take on the weighted directed case of the graph-theoretic lemma and for several interesting discussions during the preparation of this paper.
\subsection*{Tools and AI use disclosure} The author derived the mathematics and wrote the entire content of this paper. A standard frontier AI tool was used to check grammatical mistakes and get suggestions on exposition. The author is aware that AI can improve the results of this paper.

\section{Biclique partitions}
\label{sec:graph}
The question to explore first concerns partitioning the edges of a simple graph $G=(V,E)$ into complete bipartite subgraphs. The \emph{cost} of a complete bipartite subgraph is the number of its vertices, and the total cost of a partition is the sum of the costs of all its members. Taking each edge as a copy of $K_{1,1}$ gives a trivial edge partition of total cost $2|E|\le n(n-1)$, where $n=|V|$. \cref{lem:bicliquecover} improves this bound by a logarithmic factor. Chung, Erd\H{o}s, and Spencer \cite{CES} showed that the worst-case minimum total vertex cost is of order $n^2/\log n$ for both biclique covers and biclique partitions. Their lower bound uses a random graph, and their upper bound uses a greedy decomposition.

Furthermore, Erd\H{o}s and Pyber \cite{EP} showed the existence of a partition of the edges into complete bipartite subgraphs such that each vertex belongs to $O(n/\log n)$ members of the partition. Summing over the vertices gives upper bounds of order equal to the ones in \cite{CES} and \cref{lem:bicliquecover}. Csirmaz, Ligeti, and Tardos\cite[\S3, Lemma 1]{CLT} use a block construction similar to the one below to prove the Erd\H{o}s--Pyber theorem for graphs. Section~4 of their paper extends the result to uniform hypergraphs. 

The proof of \cref{lem:bicliquecover} below is constructive and motivates the proof of the weighted, directed version in \cref{lem:weightedlem}.
\begin{lemma}
    \label{lem:bicliquecover}
    Every simple graph on $n\ge 2$ vertices admits a partition into complete bipartite subgraphs of total cost at most $6\log 2 (n^2 /\log n)$.
\end{lemma}
\begin{proof}
    Let $k$ be the largest positive integer such that $k2^k \le n$. Partition $V$ into $r=\ceil{n/k}$ blocks $J_1,\dots,J_r$ of size at most $k$.

    Consider a block $J=J_i$ and let $U_i=\bigcup_{s>i} J_s$. For each $I \subseteq J$, let
    \[
    V_{I,J} = \{ v \in U_i \mid N(v) \cap J=I\},
    \]
    where $N(v)$ is the neighbourhood of $v$. Whenever $I$ and $V_{I,J}$ are nonempty, the edges between them form a complete bipartite subgraph. Every edge between distinct blocks occurs exactly once in these subgraphs. Declare these subgraphs to be in the partition. The sets $V_{I,J}$ partition $U_i$, and each vertex of $J$ belongs to exactly $2^{|J|-1}$ subsets of $J$. Writing $j=|J|$, the total cost for this block is at most
    \[
    \sum_{I \subseteq J} \left(|V_{I,J}|+|I|\right) = |U_i| +j2^{j-1} \le n-j+j2^{j-1}.
    \]
    Within a block, declare each edge individually to be a complete bipartite subgraph $K_{1,1}$ in our partition. The individual edges in a block $J$ contribute at most $2\binom{|J|}{2}\le |J|(k-1)$ to the cost. Summing over the blocks and using $\sum_{J} |J| =n$, the total cost $C$ satisfies
    \[
    C \le n(r-1) +n2^{k-1}+n(k-1) \le \frac{n^2}{k} + n2^k \le \frac{2n^2}{k}.
    \]
    Here $r-1 < n/k$, $k-1 \le 2^{k-1}$, and $k2^k \le n$ were used. By maximality of $k$ and the inequality $k+1 \le 2^k$,
    \[
    n < (k+1)2^{k+1} \le 2^{2k+1} \le 2^{3k}.
    \]
    Thus, for every $n \ge 2$, the total cost satisfies
    \[
    C \le \frac{6n^2}{\log_2 n}=6\log2 \frac{n^2}{\log n}. \qedhere
    \]
\end{proof}
The next lemma is a weighted, directed version of \cref{lem:bicliquecover} for the application in \cref{sec:sublog}. For related results on matrix coverings, see Tuza \cite{T}. The graphs considered here are loopless directed graphs with at most one edge from $v$ to $u$ for each ordered pair $(v,u)$. Each edge has positive weight. For $v,u \in V$, let $w(v,u)$ be the weight of the edge $v \to u$ if it exists, and set $w(v,u)=0$ otherwise. 

A \emph{directed biclique} with initial side $A$ and terminal side $B$ consists of all edges $v \to u$ with $v \in A$ and $u \in B$, where $A$ and $B$ are disjoint. As before, its cost is $|A|+|B|$ and the total cost of a partition into directed bicliques is the sum of the costs of all its members.

The proof of \cref{lem:weightedlem} below is the block argument adapted for weighted directed graphs and additionally records the edge weights in the partition. The explicit constants and the common weight at each terminal vertex are used in the proof of \cref{thm:sublogdiam}.

\begin{lemma}
    \label{lem:weightedlem}
    Let $p$ be an odd prime and let $G$ be a weighted directed graph on $n \ge 2$ vertices with edge weights in $\{1, \dots, (p-1)/2\}$. The edge set of $G$ admits a partition into directed bicliques of total cost at most $6\log(\frac{p+1}{2})(n^2/\log n)$. Moreover, within each directed biclique, all edges ending at a given terminal vertex have the same weight. 
\end{lemma}
\begin{proof}
    Put $W=\{0,1,\dots,(p-1)/2\}$ and $q=|W|=(p+1)/2$. If $2\le n <q$, declaring each edge individually as a directed biclique gives a partition of cost at most $2n(n-1) < 2n^2/\log_q n$. So suppose $n \ge q$. Let $k$ be the largest positive integer such that $kq^k \le n$, and partition $V$ into $r=\ceil{n/k}$ blocks of size at most $k$.

    Consider a block $J$. For $v \in V \setminus J$, record the edges from $v$ into $J$ by the function $f_v: J \to W$ given by $f_v(u)=w(v,u)$. For each $f:J \to W$, let
    \[
    P_f=\{v \in V \setminus J \mid f_v=f\}, \quad \supp(f)=\{u \in J \mid f(u) \ne 0\}.
    \]
    Whenever both sets are nonempty, declare the directed biclique from $P_f$ to $\supp(f)$ to be in the partition. Every edge of this biclique ending at $u$ has weight $f(u)$. Each edge $v \to u$ from $V\setminus J$ into $J$ belongs to exactly one such biclique, namely the one with pattern $f_v$.

    Write $j=|J|$. Since the sets $P_f$ partition $V\setminus J$, the initial sides of the directed bicliques contribute at most $n-j$ to the cost. For each $u \in J$, there are $(q-1)q^{j-1}$ functions $f$ for which $u \in \supp(f)$. Thus the terminal sides of the directed bicliques contribute at most
    \[
    \sum_f |\supp(f)| = j(q-1)q^{j-1}.
    \]
    Running over all blocks accounts for every edge between distinct blocks exactly once. Within a block, declare each edge individually to be a directed biclique in the partition. Each vertex is the initial vertex of at most $(k-1)$ such edges, so they add at most $2n(k-1)$ to the cost. Summing over the blocks and using $\sum_J |J|=n$ says that the total cost $C$ of the partition satisfies
    \[
    C \le n(r-1) + n(q-1)q^{k-1} + 2n(k-1) \le \frac{n^2}{k} + nq^k \le \frac{2n^2}{k}.
    \]
    Here $r-1 < n/k$, $2(k-1) \le 2^{k-1} \le q^{k-1}$, and $kq^k \le n$ were used. By maximality of $k$,
    \[
    n < (k+1)q^{k+1} \le q^{2k+1} \le q^{3k},
    \]
    since $k+1\le 2^k \le q^k$. Combining this with the case $n < q$, the total cost satisfies, for every $n \ge 2$,
    \[
    C \le \frac{6n^2}{\log_q n}=6\log\left(\frac{p+1}{2}\right) \frac{n^2}{\log n}. \qedhere
    \]
\end{proof}

\section{Sublogarithmic diameter}
\label{sec:sublog}
Let $p$ be a prime and let $G$ be a finite $p$-group. The \emph{Frattini class} of $G$ is the length of its shortest central series with elementary abelian factors. Equivalently, if $P_1(G)=G$ and $P_{i+1}(G)=P_i(G)^p[P_{i}(G),G]$, then the Frattini class is the smallest integer $c$ for which $P_{c+1}(G)=1$. Since $P_2(G)=\Phi(G)$ is the Frattini subgroup, the groups of Frattini class at most $2$ are precisely those for which $\Phi(G)$ is central and elementary abelian. Such a group has Frattini class exactly $2$ when $\Phi(G) \ne 1$.

Following Eberhard and Sabatini \cite[\S3]{ES}, let $\mathcal{H}_p(d,n)$ denote the family of finite $p$-groups $G$ of Frattini class at most $2$ such that
\[
[G:\Phi(G)]=p^d, \quad |\Phi(G)|=p^n.
\]
By the Burnside basis theorem, $d$ is the minimal number of generators of $G$. Higman's description \cite{H} shows that the family $\mathcal{H}_p{(d, \binom{d+1}{2}) }$ contains a single isomorphism class. Denote this group by $H_{p,d}$ and call it the \emph{free Frattini-class-2 $p$-group on d generators}.

Write $H=H_{p,d}$, $V=H/\Phi(H)$, and $W=\Phi(H)$. Use additive notation for $V$ and $W$ when viewing them as $\F_p$-vector spaces. If $x_1,\dots,x_d$ generate $H$, their images $e_1,\dots,e_d$ form a basis of $V$, and the elements
\[
x_i^p \quad (1\le i\le d), \qquad [x_i,x_j] \quad (1\le i < j \le d)
\]
form a basis of $W$ as they generate $W$ and their number is $d + \binom{d}{2}=\dim W$. The commutator induces a linear map $B: \Lambda^2V \to W$, given by $B(u \wedge w) = [\tilde{u},\tilde{w}]$, where tildes denote lifts to $H$. The power map $F:V \to W$, given by $F(v)=\tilde{v}^p$, is also well defined, since $W$ is central of exponent $p$. Commutators are central, so $(xy)^m=x^my^m[y,x]^{\binom{m}{2}}$. For odd $p$, this combined with the fact that $p \mid \binom{p}{2}$ shows that $F$ is linear. For $p=2$, $F$ is a quadratic map, with
\[
F(u+v)=F(u)+F(v)+B(u \wedge v).
\]
To use the same coordinates in both cases, let $L: V \to W$ be the linear map determined by $L(e_i)=x_i^p$. For odd $p$, this is the same as $F$, while for $p=2$ it is the linear extension of the values of $F$ on the chosen basis. The basis of $W$ above gives an isomorphism
\[
A: V \oplus \Lambda^2 V \to W, \quad A(v,\xi)= L(v)+B(\xi).
\]

It is now time to prove \cref{thm:sublogdiam}; the idea is to associate a graph to each element $\xi \in \Lambda^2 V$ and apply \cref{lem:bicliquecover} for $p=2$ and \cref{lem:weightedlem} for $p$ odd.
\begin{proof}[Proof of \cref{thm:sublogdiam}]
    Let $d\ge 2$ and let $X=\{x_1,\dots,x_d\}$ be a minimal generating set of $H=H_{p,d}$. By the Burnside basis theorem, their images $e_1,\dots,e_d$ form a basis of $V$. Fix $g \in H$ and write its image in $V$ in the basis $e_1, \dots, e_d$. The remaining factor lies in $W=\Phi(H)$, so it is a product of powers of the $x_i^p$ and an element $B(\xi)$ with $\xi \in \Lambda^2 V$. Since the $x_i^p$ are central, we may absorb them into the powers of the $x_i$ and write
    \[
    g=x_1^{t_1}\cdots x_d^{t_d} B(\xi), \quad \xi= \sum_{1\le i<j\le d} a_{i,j} e_i \wedge e_j.
    \]
    As $x_i^{p^2}=1$, we have $\ell_X(x_1^{t_1}\cdots x_d^{t_d})\le d\floor{p^2/2}$. It remains to bound $\ell_X(B(\xi))$. In what follows, products of generators indexed by an ordered set are taken in increasing order.

    When $p=2$, $a_{i,j} \in \{0,1\}$. Given $\xi \in \Lambda^2 V$, form the simple graph on $\{1,\dots,d\}$ whose edges are pairs $\{i,j\}$ whenever $a_{i,j}=1$ with $i < j$. By \cref{lem:bicliquecover}, its edges admit a partition into complete bipartite subgraphs. Since $e_j \wedge e_i =e_i \wedge e_j$ in characteristic $2$, a biclique with parts $S, T$ contributes
    \[
    \sum_{i \in S, j \in T} e_i \wedge e_j = \left(\sum_{i \in S} e_i \right) \wedge \left(\sum_{j \in T} e_j  \right)
    \]
    to $\xi$. Applying $B$ to the above gives the commutator
    \[
    \left[\prod_{i \in S} x_i , \prod_{j \in T} x_j \right]
    \]
    of length in $X$ at most $2(|S|+|T|)$. Each edge occurs exactly once, so multiplying these commutators gives $B(\xi)$. Thus its word length is at most twice the total cost of the partition, giving
    \[
    \ell_X(B(\xi)) \le 12\log2 \frac{d^2}{\log d}.
    \]
    To bound $\ell_X(g)$, use the triangle inequality 
    \[
    \ell_X(g) \le \ell_X(x_1^{t_1}\cdots x_d^{t_d})+\ell_X(B(\xi)) \le 2d+ 12\log2 \frac{d^2}{\log d}.
    \]
    Using the inequality $ed \le d^2 / \log d$ gives the bound
    \[
    \ell_X(g) \le (12\log 2 + \frac{2}{e})\frac{d^2}{\log d}.
    \]

    When $p$ is odd, let $s_{i,j} \in \{-(p-1)/2,\dots,(p-1)/2\}$ represent $a_{i,j}$ in $\F_p$. For $i < j$, draw $i \to j$ with weight $s_{i,j}$ if $s_{i,j}>0$, and $j \to i$ with weight $-s_{i,j}$ if $s_{i,j}<0$. Draw no edge when $s_{i,j}=0$. Reversing the edge accounts for the sign, since $e_i \wedge e_j = -e_j \wedge e_i$. This construction forms a weighted directed graph on $d$ vertices with edge weights in $\{1,\dots,(p-1)/2\}$. By \cref{lem:weightedlem}, its edges admit a partition into directed bicliques. In a directed biclique $S \to T$ of the resulting partition, let $b_j$ be the common weight of the edges ending at $j \in T$. Its contribution to $\xi$ is
    \[
    \sum_{i \in S, j \in T} b_j e_i \wedge e_j = \left(\sum_{i \in S} e_i\right) \wedge \left(\sum_{j \in T} b_je_j\right).
    \]
    Applying $B$ now gives
    \[
    \left[\prod_{i \in S} x_i , \prod_{j \in T} x_j^{b_j} \right].
    \]
    This word has length at most $2(|S|+\sum_{j \in T} b_j) \le (p-1)(|S|+|T|)$. Multiplying over the edge partition and using its total cost bound gives
    \[
    \ell_X(B(\xi)) \le 12\left( \frac{p-1}{2} \right) \log \left( \frac{p+1}{2} \right) \frac{d^2}{\log d}.
    \]
    Using the triangle inequality for $\ell_X(g)=\ell_X(x_1^{t_1}\cdots x_d^{t_d} B(\xi))$ as in the $p=2$ case gives
    \[
    \ell_X(g) \le \floor{\frac{p^2}{2}}d+12\left( \frac{p-1}{2} \right) \log \left( \frac{p+1}{2} \right) \frac{d^2}{\log d}.
    \]
    Using the inequality $ed \le d^2/\log d$ again gives
    \[
    \ell_X(g) \le \left(12\left( \frac{p-1}{2} \right) \log \left( \frac{p+1}{2}\right) + \floor{\frac{p^2}{2}} \frac1e\right) \frac{d^2}{\log d}.
    \]

    For a cleaner-looking bound for both cases, one can set $K_p = \floor{p^2/2}+12\floor{p/2}\log(\floor{p/2}+1)$ and realizing that the preceding estimates hold for every $g \in H$ and every minimal generating set $X$ gives
    \begin{equation}
    \label{diambound}
    \diam(H_{p,d})\le K_p \frac{d^2}{\log d}.
    \end{equation}
    Finally, $\log |H_{p,d}| =\frac{1}{2}d(d+3)\log p$. If $d \ge \max\{3, \ceil{\log p}\}$, then $\frac{1}{2}d^2\log p \le \log|H_{p,d}| \le d^3$, so $\log \log |H_{p,d}| \le 3\log d$. Hence,
    \[
    \diam(H_{p,d}) \le \frac{6K_p}{\log p} \frac{\log|H_{p,d}|}{\log \log|H_{p,d}|}
    \]
    proving \cref{thm:sublogdiam} with constant $C_p=6K_p/\log p$.
\end{proof}
\section{Concluding remarks}
\label{sec:conc}
This section lists some easy consequences of \cref{thm:sublogdiam} and contains a brief discussion. Every $G \in \mathcal{H}_p(d,n)$ is a quotient of $H_{p,d}$ by a subgroup of $\Phi(H_{p,d})$. Therefore, the diameter bound \cref{diambound} passes to every group in $\mathcal{H}_p(d,n)$:
\begin{corollary}
    For fixed $p$, every $G \in \mathcal{H}_p(d,n)$ satisfies
    \[
    \diam(G) = O_p\left( \frac{d^2}{\log d} \right)
    \]
    uniformly in $n$ as $d \to \infty$.
\end{corollary}
If one chooses the Frattini subgroup to be large, then further groups with sublogarithmic diameter arise:
\begin{corollary}
    Fix $p$. If $G \in \mathcal{H}_p(d,n)$ with $n \asymp d^2$, then $\diam(G)=o(\log |G|)$ as $d \to \infty$, uniformly for fixed comparison constants.
\end{corollary}
In fact, as long as $n\log d/d^2 \to \infty$ the groups in $\mathcal{H}_p(d,n)$ have sublogarithmic diameter. In the other direction, the Cayley graph of $G/\Phi(G)$ with respect to a basis has diameter $\floor{p/2}d$. Lifting that basis to $G$ shows that $n/d \to \infty$ is necessary for sublogarithmic worst-case diameter. It would be interesting to determine how far the sufficient condition can be weakened towards this necessary one.

The note concludes by proving the diameter lower bound with constant $c=1$ mentioned in the introduction:
\begin{lemma}
\label{lem:lowerbound}
    Every finite group $G$ with $\log \log |G| \ge 3$ satisfies
    \[
    \diam(G) \ge \frac{\log |G|}{\log \log |G|}.
    \]
\end{lemma}
\begin{proof}\label{lem:bonus}
    Let $X=\{x_1,\dots,x_d\}$ be a minimal generating set and consider the element $g=x_1x_2\cdots x_d$. We claim that $\ell_X(g)=d$. Clearly, $\ell_X(g) \le d$. Suppose $\ell_X(g) <d$. Then there exists a representation of $g$ of length less than $d$ using elements of $X \cup X^{-1}$. This means that for some $i$, by the pigeonhole principle, $x_i$ and $x_i^{-1}$ are not used in that representation. So $g \in \langle x_1, \dots, x_{i-1}, x_{i+1}, \dots, x_d \rangle$. On the other hand, $x_i = (x_1\cdots x_{i-1})^{-1} g (x_{i+1} \cdots x_d)^{-1} \in \langle x_1, \dots, x_{i-1}, x_{i+1}, \dots, x_d \rangle$, contradicting minimality of $X$. Therefore, $r=\diam(G,X) \ge d$. Thus,
    \[
    |G| \le (2d+1)^r \le (2r+1)^r
    \]
    gives $\log |G| \le r\log (2r+1)$. Now suppose that $r < \log |G| / \log \log |G|$. Since $\log \log |G| \ge 3$, one has $2r+1 < \frac{2\log|G|}{3} +1 \le \log |G|$. Consequently,
    \[
    \log |G| \le r\log (2r+1) \le r \log \log |G| <\log|G|,
    \]
    a contradiction. Therefore, $\diam(G) \ge \log |G| /\log \log |G|$.
\end{proof}
It is an interesting question what the asymptotically optimal constant $c$ in the lower bound for the diameter is.

\bibliographystyle{alpha}
\bibliography{references}
\end{document}